\pdfoutput=1
\documentclass[11pt]{amsart}
\usepackage[margin=1.15in]{geometry}
\usepackage{amssymb,amsmath,amsthm,graphicx}
\usepackage[colorlinks=true,linkcolor=blue,citecolor=blue,urlcolor=blue]{hyperref}

\newtheorem{theorem}{Theorem}[section]
\newtheorem{lemma}[theorem]{Lemma}
\newtheorem{proposition}[theorem]{Proposition}

\theoremstyle{remark}
\newtheorem{remark}[theorem]{Remark}

\newcommand{\R}{\mathbb{R}}
\newcommand{\E}{\mathbb{E}}
\newcommand{\Var}{\operatorname{Var}}
\newcommand{\Hess}{\operatorname{Hess}}
\newcommand{\T}{\mathsf{T}}
\numberwithin{equation}{section}

\begin{document}

\title[Riesz charges on a simplex]{A sharp four-equilibrium bound for three positive Riesz charges and uniqueness of the minimum on a simplex}

\author{Sean Moran}
\address{S.~Moran: Independent Researcher, London, United Kingdom}
\email{sean.j.moran@gmail.com}
\author{Francesco Cordella}
\address{F.~Cordella: ENEA, Frascati Research Centre, Frascati (Rome), Italy}
\email{francesco.cordella@enea.it}

\date{14 December 2026}


\begin{abstract}
Let $N$ positive point charges sit at affinely independent points of Euclidean space, and let $V$ be their Riesz potential with an arbitrary exponent $\alpha>0$. We prove that the restriction of $V$ to the affine span of the charges has at most one critical point with positive semidefinite Hessian, and that every local minimum is nondegenerate; in particular there is at most one local minimum. For three charges this gives a sharp bound: $V$ has at most four equilibria in every ambient dimension, with no nondegeneracy or finiteness assumption, and a configuration with four equilibria consists, in the plane of the charges, of one nondegenerate minimum and three nondegenerate saddles. We list the possible configurations with fewer equilibria and show by an explicit family that each of them occurs for every exponent. Four is the value proposed by Maxwell; the Coulomb potential is the case $\alpha=1/2$. Equilibria are represented by barycentric coordinates and identified with the critical points of a positive variational quotient $Q$ on the simplex; at corresponding critical points the Hessians of $-\log Q$ and of the restricted potential have the same inertia. Two critical points at which these Hessians are positive semidefinite are excluded by comparing second derivatives at the two ends of the chord joining them. We give two independent proofs of this step: one by a moment inequality for weighted finite samples, the other by a strict log-convexity property of the negative second derivative of power means of positive affine functions, which also yields the nondegeneracy of minima and may be of independent interest.
\end{abstract}

\maketitle

\section{Introduction}

Maxwell discussed the number of equilibria generated by point charges in Section~113 of his \emph{Treatise} and proposed the bound $(k-1)^2$ for $k$ charges \cite{Maxwell}. His supporting argument is incomplete. Gabrielov, D.~Novikov and Shapiro later proved general finiteness results and obtained the bound twelve for three positive charges \cite{GNS}. Tsai proved the bound four for three equal charges in the Coulomb case \cite{Tsai}.

Two papers from July 2026 changed the picture. Arathoon, Ball and Kvalheim constructed five positive charges with at least twenty-four nondegenerate Coulomb equilibria, so Maxwell's formula fails in general \cite{ABK}. Gabrielov, Dm.~Novikov, T.~Novikov and Shapiro then proved that three positive charges have at most six nondegenerate equilibria for every positive Riesz exponent \cite{GNNS}. They observed that the planar index relation, by which the number of equilibria equals $2m_0+2$, makes the bound four equivalent to $m_0\le 1$, where $m_0$ is the number of planar local minima.

For the Coulomb exponent the bound four has since been obtained in several ways. Kintali proved it for three charges of arbitrary sign whose critical set is finite, using a projective charge map, degree theory and a cusp count \cite{Kintali}; for charges of one sign the finiteness hypothesis is supplied by the theorem of Enciso and Peralta-Salas \cite{EPS}. Uyar gave a Lean~4 proof of the noncollinear Coulomb case for charges of arbitrary sign with nondegenerate equilibria \cite{Uyar}, and Besevic a computer-assisted proof for three positive noncollinear Coulomb charges, which includes degenerate equilibria and describes the bifurcation set in the plane of the charge ratios \cite{Besevic}. All of these concern the exponent $\alpha=1/2$.

The present paper treats every positive Riesz exponent, by a different method. It proves $m_0\le1$ without any nondegeneracy assumption, shows that the same statement holds for any number of positive charges at the vertices of a simplex, proves that minima are always nondegenerate, and deduces a description of the equilibria of three charges.

\begin{theorem}[Uniqueness]\label{thm:simplex}
Let $N\ge 2$, let $a_1,\dots,a_N\in\R^n$ be affinely independent, let $q_1,\dots,q_N>0$ and $\alpha>0$. The restriction of
\[
V_\alpha(p)=\sum_{i=1}^{N} q_i\,\|p-a_i\|^{-2\alpha}
\]
to the affine span of $a_1,\dots,a_N$ has at most one critical point at which its Hessian is positive semidefinite. In particular it has at most one local minimum.
\end{theorem}

\begin{theorem}[Nondegeneracy]\label{thm:nondeg}
Under the assumptions of Theorem~\ref{thm:simplex}, every local minimum of the restriction of $V_\alpha$ to the affine span of the sources is nondegenerate: its Hessian there is positive definite.
\end{theorem}

No assumption is made on the other critical points. The statements about minima have content only for $\alpha>(N-3)/2$, and in that range the value one is attained (Remark~\ref{rem:threshold}).

\begin{theorem}[Three charges]\label{thm:three}
Let $a_1,a_2,a_3$ be distinct points of $\R^n$, $n\ge 2$, let $q_1,q_2,q_3>0$ and $\alpha>0$. Then $V_\alpha$ has at most four critical points; no nondegeneracy or finiteness assumption is made. If the sources are collinear there are exactly two equilibria. If they are noncollinear, exactly one of the following holds:
\begin{enumerate}
\item[(i)] two equilibria, both nondegenerate saddles;
\item[(ii)] four equilibria: one nondegenerate minimum and three nondegenerate saddles;
\item[(iii)] three equilibria: two nondegenerate saddles and one degenerate equilibrium of index $0$;
\item[(iv)] two equilibria: one nondegenerate saddle and one degenerate equilibrium of index $-1$.
\end{enumerate}
Here saddles, minima and indices refer to the restriction of $V_\alpha$ to the plane of the sources. In particular a configuration with four equilibria has only nondegenerate equilibria, and there are four equilibria exactly when there is a local minimum. Case (ii) occurs for every $\alpha>0$, for instance for equal charges at the vertices of an equilateral triangle. More precisely, all four cases occur for every $\alpha>0$: they are realised by the sources $(-1,0)$, $(1,0)$, $(0,1)$ with charges $(1,1,q)$ as $q$ varies (Proposition~\ref{prop:family}).
\end{theorem}

For the Coulomb potential in $\R^3$, the case $\alpha=1/2$, the bound four follows from \cite{Kintali} and \cite{EPS}, and it is obtained without nondegeneracy assumptions in \cite{Besevic}, where the numbers and types of equilibria on the four strata of the bifurcation set are those of cases (i)--(iv). For the other exponents the best previous bound was six, for nondegenerate equilibria \cite{GNNS}.

\begin{figure}[t]
\centering
\includegraphics[width=\textwidth]{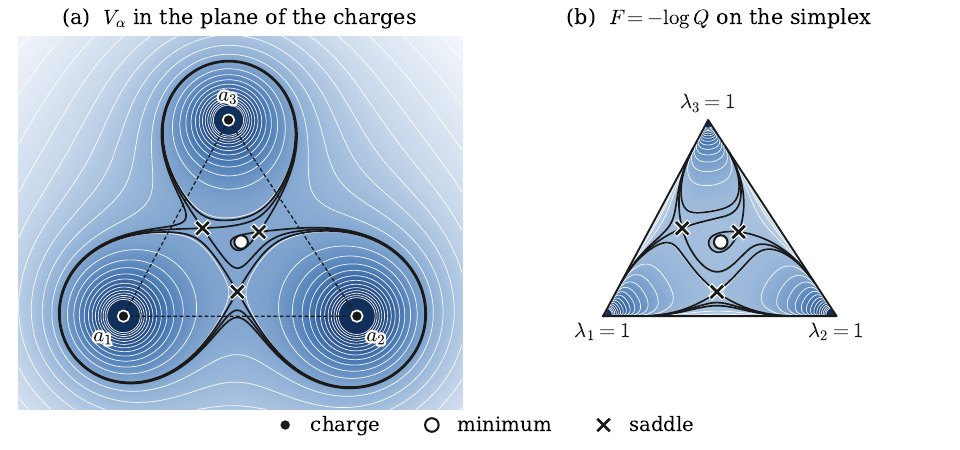}
\caption{Three positive Coulomb charges with four equilibria: $\alpha=1/2$, sources $a_1=(0,0)$, $a_2=(1,0)$, $a_3=(0.45,\,0.84)$, charges $q=(1,\,1.12,\,0.9)$. (a) Level curves of $V_\alpha$ in the plane of the charges. (b) Level curves of $F=-\log Q$ on the barycentric simplex, drawn over the same triangle through $p=\sum_i\lambda_ia_i$ and at the same scale. The two functions have the same critical points, of the same type, and $F=\alpha^{-1}\log V_\alpha$ there (Lemmas~\ref{lem:critical}, \ref{lem:hessian} and \ref{lem:duality}). The heavy curves are the level sets through the three saddles. Darker shading means larger values.}
\label{fig:duality}
\end{figure}

The proof has four ingredients. First, every equilibrium has positive barycentric coordinates with respect to the sources, and the projective charge vector for which a given point is an equilibrium is an explicit function of those coordinates. Second, for fixed charges this relation is the critical-point equation of a quotient $Q$ on the simplex. Third, a Hessian identity shows that the Hessian of the potential in the affine span of the sources and the Hessian of $F=-\log Q$ have the same inertia, so that minima of the potential correspond to local maxima of $Q$ (Figure~\ref{fig:duality}). Finally, a one-dimensional comparison along the chord between two critical points shows that the second derivatives of $\log Q$ at the two ends cannot both be nonpositive. Along a chord, $Q$ is the quotient of a quadratic polynomial by a power mean of positive affine functions, and we give two proofs of this last step: a moment inequality for weighted finite samples (Section~\ref{sec:moment}) and a strict log-convexity property of the second derivative of a power mean (Section~\ref{sec:logconvex}). Neither proof uses the number of charges or the dimension. This route does not use the Rolle--Khovanskii reduction of \cite{GNS,GNNS}.

Theorem~\ref{thm:nondeg} rests on a duality between the potential and the quotient: each is the partial maximum of one function of the pair $(p,\lambda)$ (Section~\ref{sec:duality}). With it, a degenerate minimum of the potential would give a degenerate minimum of $F$, and the power-mean lemma excludes this by a fourth-order computation along a null direction of the Hessian.

For three charges the planar Laplacian of $V_\alpha$ is positive, so every equilibrium either has positive semidefinite Hessian or is a nondegenerate saddle. Theorem~\ref{thm:simplex} allows one equilibrium of the first kind, a perturbation argument with the index formula allows three of the second, and Theorem~\ref{thm:nondeg} with the index formula gives the list of cases. An explicit isosceles family, in which only one charge varies, shows that every case occurs (Section~\ref{sec:family} and Figure~\ref{fig:bifurcation}).

\subsection*{Origin of the arguments} The quotient $Q$, the chord argument and the moment-inequality proof for three charges are from a manuscript of the first author dated 4 August 2026. The formulation for $N$ charges on a simplex, the Hessian identity of Lemma~\ref{lem:hessian} in its dimension-free form and the log-convexity proof are from a note of the second author dated 10 December 2026 \cite{CordellaNote}, written when only an outline of that manuscript was public. The removal of the nondegeneracy assumptions, the duality of Section~\ref{sec:duality}, the nondegeneracy of minima, the description of the equilibria of three charges and the explicit family of Section~\ref{sec:family} were obtained while merging the two texts.

\section{Barycentric geometry and the charge map}\label{sec:bary}

Throughout, $a_1,\dots,a_N\in\R^n$ are affinely independent, $\Pi$ is their affine span, of dimension $N-1$, and $T\Pi$ is its space of directions. Put
\[
d=\alpha+1>1,\qquad R_i=R_i(p)=\|p-a_i\|^2 .
\]
After removing a common positive factor from the gradient, define
\begin{equation}\label{eq:field}
E(p,q)=\sum_{i=1}^{N} q_i\,\frac{p-a_i}{R_i^{\,d}},\qquad \nabla V_\alpha=-2\alpha\,E .
\end{equation}
Points of $\Pi$ are written $p=\sum_i\lambda_i a_i$ with $\sum_i\lambda_i=1$; the barycentric coordinates $\lambda$ are unique. The open simplex is the set where all $\lambda_i>0$.

\begin{lemma}\label{lem:bary}
\begin{enumerate}
\item Every equilibrium of $V_\alpha$ in $\R^n$ lies in the open simplex.
\item A point $p=\sum_i\lambda_ia_i$ of the open simplex is an equilibrium exactly for the projective charge vector
\begin{equation}\label{eq:chargemap}
q_i\ \propto\ \lambda_i R_i^{\,d}.
\end{equation}
\item At an equilibrium, normalise $q_i=\kappa\,\lambda_iR_i^{\,d}$ with $\kappa>0$, and let
\[
n_i=\frac{p-a_i}{\sqrt{R_i}},\qquad S=\sum_i\lambda_i\,n_in_i^{\T}.
\]
Then $S$ is positive definite on $T\Pi$ with trace one, the Hessian of $V_\alpha$ at $p$ preserves the splitting $\R^n=T\Pi\oplus(T\Pi)^\perp$, and
\begin{equation}\label{eq:hessV}
\Hess V_\alpha\big|_{T\Pi}=2\alpha\kappa\,\bigl(2d\,S-I\bigr),\qquad \Hess V_\alpha\big|_{(T\Pi)^\perp}=-2\alpha\kappa\,I .
\end{equation}
In particular $p$ is nondegenerate for $V_\alpha$ on $\R^n$ if and only if it is nondegenerate for the restriction $V_\alpha|_\Pi$, and it is a nondegenerate local minimum of $V_\alpha|_\Pi$ if and only if $2dS-I$ is positive definite on $T\Pi$.
\end{enumerate}
\end{lemma}

\begin{proof}
At an equilibrium set $w_i=q_i/R_i^{\,d}>0$. The equation $E=0$ gives $p=\sum_i\lambda_ia_i$ with $\lambda_i=w_i/\sum_jw_j>0$, which proves (1) and one direction of (2). Conversely, substituting \eqref{eq:chargemap} into \eqref{eq:field} gives a positive multiple of $\sum_i\lambda_i(p-a_i)=p-\sum_i\lambda_ia_i=0$.

For (3), differentiating \eqref{eq:field} in $p$ at fixed charges gives
\[
D_pE=\sum_i\frac{q_i}{R_i^{\,d}}\bigl(I-2d\,n_in_i^{\T}\bigr)=\kappa\,\bigl(I-2d\,S\bigr),
\]
because $q_i/R_i^{\,d}=\kappa\lambda_i$ and $\sum_i\lambda_i=1$. Here $S$ is regarded as a symmetric operator on $\R^n$; its range is spanned by the vectors $p-a_i$, which lie in $T\Pi$ and span it, since $p$ is an interior point and the only linear relation among them is $\sum_i\lambda_i(p-a_i)=0$. Hence $S$ vanishes on $(T\Pi)^\perp$ and is positive definite on $T\Pi$, and $\operatorname{tr}S=\sum_i\lambda_i=1$. Since $\Hess V_\alpha=-2\alpha D_pE$, this is \eqref{eq:hessV}.
\end{proof}

In words, the barycentric coordinates of an equilibrium are the normalised effective weights $q_i/R_i^{\,d}$. Since the normal eigenvalues in \eqref{eq:hessV} are negative, $V_\alpha$ has no local minimum in $\R^n$ when $n>N-1$; the minima in question are those of the restriction to $\Pi$.

Let $d_{ij}=\|a_i-a_j\|$ and define the weighted variance
\begin{equation}\label{eq:J}
J(\lambda)=\sum_{i<j}d_{ij}^2\,\lambda_i\lambda_j .
\end{equation}
The parallel-axis identity gives $J=\sum_i\lambda_iR_i$ on $\sum_i\lambda_i=1$. If the $\lambda_i$ are differentiated as independent variables and the result is evaluated on $\sum_i\lambda_i=1$, then
\begin{equation}\label{eq:dJ}
\frac{\partial J}{\partial\lambda_i}=\sum_jd_{ij}^2\lambda_j=R_i+J .
\end{equation}
Moreover, for every $v\in\R^N$ with $\sum_iv_i=0$,
\begin{equation}\label{eq:d2J}
\sum_{i,j}d_{ij}^2\,v_iv_j=-2\,\Bigl\|\sum_iv_ia_i\Bigr\|^2 .
\end{equation}

\section{A variational quotient and its local type}\label{sec:quotient}

For fixed charges put
\[
r=\frac{\alpha}{\alpha+1}=1-\frac1d\in(0,1),\qquad c_i=q_i^{1/d},
\]
and on the open simplex define
\begin{equation}\label{eq:Q}
G(\lambda)=\sum_ic_i\lambda_i^{\,r},\qquad Q(\lambda)=\frac{J(\lambda)}{G(\lambda)^{1/r}},\qquad F=-\log Q .
\end{equation}
As functions of independent variables, $J$ is homogeneous of degree two and $G^{1/r}$ of degree one.

\begin{lemma}\label{lem:critical}
The critical points of $Q$ on the open simplex are exactly the equilibria of the fixed charge configuration.
\end{lemma}

\begin{proof}
By \eqref{eq:dJ}, the Lagrange equations for $\log Q$ under the constraint $\sum_i\lambda_i=1$ are
\begin{equation}\label{eq:lagrange}
\frac{R_i+J}{J}-\frac{c_i\lambda_i^{\,r-1}}{G}=\kappa .
\end{equation}
Multiplying by $\lambda_i$ and summing gives $\kappa=2-1=1$, by Euler's identity for the two homogeneous functions. Hence
\begin{equation}\label{eq:crit}
\frac{R_i}{J}=\frac{c_i\lambda_i^{\,r-1}}{G}.
\end{equation}
Since $r-1=-1/d$, raising \eqref{eq:crit} to the power $d$ gives $q_i=(G/J)^d\lambda_iR_i^{\,d}$, which is \eqref{eq:chargemap} with its projective factor. Conversely, if $q_i=\kappa'\lambda_iR_i^{\,d}$ then $c_i\lambda_i^{\,r-1}=\kappa'^{1/d}R_i$; multiplying by $\lambda_i$ and summing gives $G=\kappa'^{1/d}J$, which is \eqref{eq:crit}.
\end{proof}

\begin{lemma}[Hessian identity]\label{lem:hessian}
Let $\lambda$ be a critical point of $Q$ and $p=\sum_i\lambda_ia_i$. For every $v\in\R^N$ with $\sum_iv_i=0$, put $w=\sum_iv_ia_i\in T\Pi$. Then
\begin{equation}\label{eq:hessF}
d^2F(\lambda)[v,v]=\frac1J\;w^{\T}\Bigl(2I-\frac1d\,S^{-1}\Bigr)w ,
\end{equation}
where $S$ is the operator of Lemma~\ref{lem:bary} on $T\Pi$. Consequently the Hessian of $V_\alpha|_\Pi$ at $p$ and the Hessian of $F$ at $\lambda$ have the same inertia: the same numbers of positive, negative and zero eigenvalues. In particular one is positive semidefinite if and only if the other is, and $p$ is a nondegenerate local minimum of $V_\alpha|_\Pi$ if and only if $\lambda$ is a nondegenerate local maximum of $Q$.
\end{lemma}

\begin{proof}
Write $F=r^{-1}\log G-\log J$ and differentiate twice along $v$. By \eqref{eq:dJ} and \eqref{eq:d2J},
\[
d^2(\log J)[v,v]=-\frac{2\|w\|^2}{J}-\frac{\bigl(\sum_iv_iR_i\bigr)^2}{J^2},
\]
and directly
\[
d^2\bigl(r^{-1}\log G\bigr)[v,v]=-(1-r)\sum_i\frac{c_i\lambda_i^{\,r-2}}{G}\,v_i^2-r\Bigl(\sum_i\frac{c_i\lambda_i^{\,r-1}}{G}\,v_i\Bigr)^2 .
\]
At a critical point, \eqref{eq:crit} turns the last expression into $-(1-r)\sum_iR_iv_i^2/(\lambda_iJ)-r(\sum_iv_iR_i)^2/J^2$. Adding,
\begin{equation}\label{eq:hessFraw}
d^2F[v,v]=\frac1J\Bigl[\,2\|w\|^2-(1-r)\Bigl(\sum_i\frac{R_i}{\lambda_i}v_i^2-\frac{(\sum_iv_iR_i)^2}{J}\Bigr)\Bigr].
\end{equation}
We claim that
\begin{equation}\label{eq:Sinverse}
\sum_i\frac{R_i}{\lambda_i}v_i^2-\frac{(\sum_iv_iR_i)^2}{J}=w^{\T}S^{-1}w .
\end{equation}
Indeed $w^{\T}S^{-1}w=\max_{\xi\in T\Pi}\bigl(2\,\xi\cdot w-\xi^{\T}S\xi\bigr)$. Put $s_i=\xi\cdot(p-a_i)$. Then $\xi^{\T}S\xi=\sum_i\lambda_is_i^2/R_i$, and $\xi\cdot w=-\sum_iv_is_i$ because $\sum_iv_i=0$. As $\xi$ ranges over $T\Pi$, the vector $s$ ranges over the whole hyperplane $\sum_i\lambda_is_i=0$, because the map $\xi\mapsto s$ is injective on $T\Pi$ and both spaces have dimension $N-1$. Maximising $-2\sum_iv_is_i-\sum_i\lambda_is_i^2/R_i$ on that hyperplane with a Lagrange multiplier gives $s_i=-(R_i/\lambda_i)(v_i+\theta\lambda_i)$ with $\theta=-\sum_iv_iR_i/J$, and the maximum equals $\sum_iR_iv_i^2/\lambda_i-\theta^2J$. This proves \eqref{eq:Sinverse}, and \eqref{eq:hessF} follows from \eqref{eq:hessFraw} because $1-r=1/d$.

The map $v\mapsto w$ is a linear isomorphism from $\{\sum_iv_i=0\}$ onto $T\Pi$, so by \eqref{eq:hessF} the Hessian of $F$ has the inertia of $2I-d^{-1}S^{-1}$. Since
\[
2d\,S-I=d\;S^{1/2}\Bigl(2I-\frac1d\,S^{-1}\Bigr)S^{1/2},
\]
this is the inertia of $2dS-I$, which by \eqref{eq:hessV} is that of $\Hess V_\alpha|_{T\Pi}$. Both forms are positive definite exactly when $S>\tfrac1{2d}I$.
\end{proof}

\begin{remark}\label{rem:logit}
For $N=3$, in the logit coordinates $x_j=\log(\lambda_j/\lambda_1)$, the identity takes the form $\Hess_xF=-d^{-1}\,C_z\,D_x\eta$, where $\eta$ is the logarithmic charge-ratio map associated with \eqref{eq:chargemap} and $C_z$ is the reduced covariance matrix of the probability vector $z_i=\lambda_iR_i/J$. This is the form in which it appears in the first author's manuscript.
\end{remark}

Intuitively, a stable rest point of a test charge in $\Pi$ corresponds to a peak of $Q$ on the simplex. The rest of the argument shows that $Q$ cannot have two peaks, even degenerate ones.

\section{The chord between two critical points}\label{sec:chord}

\begin{proposition}\label{prop:onepeak}
Let $\lambda\ne\mu$ be two critical points of $Q$ on the open simplex and put $\delta=\mu-\lambda$. Then the two numbers
\[
d^2F(\lambda)[\delta,\delta],\qquad d^2F(\mu)[\delta,\delta]
\]
are not both nonnegative. Consequently $Q$ has at most one critical point at which the Hessian of $F=-\log Q$ is positive semidefinite, and in particular at most one local maximum, degenerate or not.
\end{proposition}

The second statement follows from the first, because at a local maximum of $Q$ the Hessian of $F$ is positive semidefinite. To prove the first, put $\lambda(t)=\lambda+t\delta$ and
\begin{equation}\label{eq:jhL}
j(t)=J(\lambda(t)),\qquad h(t)=G(\lambda(t))^{1/r},\qquad L(t)=\log\frac{j(t)}{h(t)}=-F(\lambda(t)) .
\end{equation}
The simplex is convex and open, so the chord extends slightly beyond both endpoints. Since $\lambda$ and $\mu$ are critical points,
\begin{equation}\label{eq:ends}
L'(0)=L'(1)=0,\qquad L''(0)=-d^2F(\lambda)[\delta,\delta],\qquad L''(1)=-d^2F(\mu)[\delta,\delta].
\end{equation}
The proposition therefore states that
\begin{equation}\label{eq:goal}
L''(0)\ \text{and}\ L''(1)\ \text{are not both}\ \le 0 .
\end{equation}
Two structural facts are used. First, by \eqref{eq:d2J}, $j$ is a quadratic polynomial with
\begin{equation}\label{eq:jpp}
j''(t)=-2D,\qquad D=\Bigl\|\sum_i\delta_ia_i\Bigr\|^2>0 ,
\end{equation}
where $D>0$ because the barycentric map is injective. Second,
\[
h(t)=\Bigl(\sum_ic_i\,\lambda_i(t)^r\Bigr)^{1/r}
\]
is a power mean of order $r\in(0,1)$ of the positive affine functions $\lambda_i(t)$, which are not all proportional to one another: they sum to one, and $\delta\ne0$.

Sections~\ref{sec:moment} and \ref{sec:logconvex} each prove \eqref{eq:goal}. The first proof gives more: an explicit positive lower bound for $L''(0)+L''(1)$.

\section{First proof: a moment inequality}\label{sec:moment}

Put $u_i(t)=\delta_i/\lambda_i(t)$ and let $\E_t$ denote expectation with weights $c_i\lambda_i(t)^r/G(\lambda(t))$. Direct differentiation gives $G'/G=r\,\E_tu$ and $G''/G=r(r-1)\,\E_tu^2$, and hence
\begin{equation}\label{eq:hderiv}
\frac{h'}{h}=\E_tu,\qquad \frac{h''}{h}=-(1-r)\,\Var_t(u).
\end{equation}
At $t=0$ let $w_i=c_i\lambda_i^{\,r}/G(\lambda)$, set $k_i=\mu_i/\lambda_i>0$, write $\E$ for expectation with weights $w_i$ and abbreviate
\begin{equation}\label{eq:moments}
A=\E(k),\quad B=\E(k^{r-1}),\quad C=\E(k^{r}),\quad M_-=\E(k^{r-2}),\quad M_+=\E(k^2).
\end{equation}
The weights at $t=1$ are the tilted weights $w_i'=w_ik_i^{\,r}/C$.

\begin{lemma}\label{lem:endpoint}
Let $\rho=j(1)/j(0)$. Then
\begin{equation}\label{eq:rho}
\rho=\frac{C(1+A)}{B+C},\qquad A-\rho=\frac{AB-C}{B+C}>0,
\end{equation}
and
\begin{align}
L''(0)&=-2(A-\rho)+(1-r)\bigl(M_+-A^2\bigr),\label{eq:L0}\\
L''(1)&=-\frac{2(A-\rho)}{\rho}+(1-r)\Bigl(\frac{M_-}{C}-\frac{B^2}{C^2}\Bigr).\label{eq:L1}
\end{align}
\end{lemma}

\begin{proof}
At $t=0$ the relative velocities are $u_i(0)=k_i-1$, so \eqref{eq:ends} and \eqref{eq:hderiv} give $j'(0)/j(0)=A-1$. The exact Taylor identity from \eqref{eq:jpp} is $j(1)=j(0)+j'(0)-D$, hence
\begin{equation}\label{eq:Dj}
\frac{D}{j(0)}=A-\rho .
\end{equation}
At $t=1$ the relative velocities are $1-k_i^{-1}$, and the tilted weights give $h'(1)/h(1)=1-B/C$. Since $j'(1)=j'(0)-2D$, stationarity at $t=1$ becomes $(2\rho-A-1)/\rho=1-B/C$. Solving this and using \eqref{eq:Dj} proves \eqref{eq:rho}; the strict inequality follows from $D>0$.

At a critical endpoint the squared first logarithmic derivatives of $j$ and $h$ are equal and cancel, so $L''=j''/j-h''/h$. At $t=0$ the variance in \eqref{eq:hderiv} is $\Var_w(k)=M_+-A^2$. At $t=1$ it is the variance of $k^{-1}$ under the tilted weights, namely $M_-/C-(B/C)^2$. Equations \eqref{eq:jpp} and \eqref{eq:Dj} now give \eqref{eq:L0} and \eqref{eq:L1}.
\end{proof}

Each endpoint curvature is thus a negative term coming from the quadratic $J$ plus a positive variance term coming from the power sum $G$. The following inequality shows that the variance terms dominate. It holds for any number of weights.

\begin{lemma}[Moment inequality]\label{lem:moment}
Let $0<r<1$, let $k_i>0$, and let $w_i>0$ be probability weights. With the notation \eqref{eq:moments},
\begin{equation}\label{eq:moment}
\bigl(M_+-A^2\bigr)+\Bigl(\frac{M_-}{C}-\frac{B^2}{C^2}\Bigr)\ \ge\ \frac{2(AB-C)}{(1-r)\,C}.
\end{equation}
\end{lemma}

\begin{proof}
Set $V_+=M_+-A^2$, $V_-=M_-/C-B^2/C^2$ and $D_0=AB-C$. The pairwise forms of the two variances and of the moment determinant are
\begin{align}
V_+&=\sum_{i<j}w_iw_j\,(k_i-k_j)^2,\label{eq:Vp}\\
C^2V_-&=\sum_{i<j}w_iw_j\,(k_i-k_j)^2\,(k_ik_j)^{r-2},\label{eq:Vm}\\
D_0&=\sum_{i<j}w_iw_j\,(k_i-k_j)\bigl(k_j^{\,r-1}-k_i^{\,r-1}\bigr).\label{eq:D0}
\end{align}
Every summand in \eqref{eq:D0} is nonnegative because $x\mapsto x^{r-1}$ is decreasing. For distinct $x,y>0$ define
\[
K_r(x,y)=\frac{\bigl(y^{r-1}-x^{r-1}\bigr)(xy)^{(2-r)/2}}{x-y}.
\]
Writing $x=me^{s}$, $y=me^{-s}$ with $s>0$, all powers of $m$ cancel and
\begin{equation}\label{eq:sinh}
K_r(x,y)=\frac{\sinh((1-r)s)}{\sinh s}\ \le\ 1-r,
\end{equation}
because $\sinh$ is convex on $[0,\infty)$ and vanishes at $0$, so $\sinh(as)\le a\sinh s$ for $0<a<1$. Applying \eqref{eq:sinh} term by term to \eqref{eq:D0} and then the Cauchy--Schwarz inequality to the pair sums \eqref{eq:Vp}--\eqref{eq:Vm} gives
\[
D_0\le(1-r)\,C\sqrt{V_+V_-}.
\]
The arithmetic--geometric mean inequality then gives $V_++V_-\ge2\sqrt{V_+V_-}\ge2D_0/((1-r)C)$, which is \eqref{eq:moment}.
\end{proof}

\begin{proof}[First proof of Proposition~\ref{prop:onepeak}]
By \eqref{eq:rho},
\begin{equation}\label{eq:factor}
2(A-\rho)\Bigl(1+\frac1\rho\Bigr)=\frac{2(AB-C)}{C}\cdot\frac{B+2C+AC}{(1+A)(B+C)}.
\end{equation}
The last factor is strictly smaller than one, since $(1+A)(B+C)-(B+2C+AC)=AB-C>0$. Adding \eqref{eq:L0} and \eqref{eq:L1} and applying Lemma~\ref{lem:moment} gives
\begin{equation}\label{eq:sumL}
L''(0)+L''(1)\ \ge\ \frac{2(AB-C)}{C}-2(A-\rho)\Bigl(1+\frac1\rho\Bigr)=\frac{2(AB-C)^2}{C(1+A)(B+C)}>0,
\end{equation}
which proves \eqref{eq:goal}.
\end{proof}

\section{Second proof: log-convexity of the second derivative of a power mean}\label{sec:logconvex}

The second proof does not compute the endpoint curvatures. It uses only that $1/Q=h/j$ along the chord, with $j$ a quadratic polynomial and $h$ a power mean, and it uses the whole chord rather than its endpoints.

\begin{lemma}[Power means]\label{lem:powermean}
Let $\ell_i(t)=\beta_i+\gamma_it$, $i=1,\dots,N$, be affine functions that are positive on an interval and not all proportional to one another, let $\pi_i>0$ and $0<r<1$, and let
\[
M(t)=\Bigl(\sum_i\pi_i\,\ell_i(t)^r\Bigr)^{1/r}.
\]
Then $-M''$ is positive and $\bigl(\log(-M'')\bigr)''>0$ on that interval. In particular $-M''$ is strictly log-convex and strictly convex, so that $M''$ is negative and strictly concave and $M^{(4)}<0$.
\end{lemma}

\begin{proof}
Let $\mathcal N=\sum_i\pi_i\ell_i^{\,r}$, $y_i=\gamma_i/\ell_i$ and $P_i=\pi_i\ell_i^{\,r}/\mathcal N$, which are probability weights; $\E$ and $\Var$ denote mean and variance of $y$ with respect to $P$. Since $y_i'=-y_i^2$ and $P_i'=rP_i(y_i-\E y)$,
\begin{equation}\label{eq:Mderiv}
\frac{M'}{M}=\E y,\qquad\frac{M''}{M}=-(1-r)\Var(y),\qquad(\log M)''=-(1-r)\,\E y^2-r\,(\E y)^2 .
\end{equation}
The difference $y_i-y_j$ equals $\Delta_{ij}/(\ell_i\ell_j)$ with $\Delta_{ij}=\gamma_i\beta_j-\gamma_j\beta_i$ constant, and the $\Delta_{ij}$ do not all vanish because the $\ell_i$ are not all proportional. Writing the variance as a sum over pairs,
\begin{equation}\label{eq:H}
-M''=\frac{1-r}{2}\,M^{1-2r}\,H,\qquad H=\sum_{i,j}\pi_i\pi_j\,\Delta_{ij}^2\,(\ell_i\ell_j)^{r-2}>0 .
\end{equation}
Each summand of $H$ has logarithmic derivative $(r-2)(y_i+y_j)$ and second logarithmic derivative $(2-r)(y_i^2+y_j^2)$. Let $\E_H$ and $\Var_H$ denote mean and variance over pairs $(i,j)$ with weights proportional to the summands, that is, to $P_iP_j(y_i-y_j)^2$. Then
\begin{equation}\label{eq:logH}
(\log H)''=(2-r)\,\E_H\bigl[y_i^2+y_j^2\bigr]+(2-r)^2\,\Var_H(y_i+y_j).
\end{equation}
The key point is a comparison of the two means. With $y,y'$ independent with law $P$,
\begin{equation}\label{eq:compare}
\E_H\bigl[y_i^2+y_j^2\bigr]-\E y^2=\frac{\E\bigl[(y-y')^2(y^2+y'^2)\bigr]}{\E\bigl[(y-y')^2\bigr]}-\E y^2=\frac{\E\bigl[y^2\,(y-\E y)^2\bigr]}{\Var(y)}\ \ge\ 0 ,
\end{equation}
where the second equality follows by expanding both expectations in the moments of $y$. Since $0\le(1-r)\E y^2+r(\E y)^2\le\E y^2$, equations \eqref{eq:Mderiv}--\eqref{eq:compare} give
\[
\bigl(\log(-M'')\bigr)''=(1-2r)(\log M)''+(\log H)''\ \ge\ \bigl[(2-r)-\max(1-2r,0)\bigr]\,\E y^2\ \ge\ \E y^2\ >\ 0 .
\]
The last inequality is strict because the $\gamma_i$ do not all vanish: otherwise the $\ell_i$ would be constants, hence proportional to one another. Hence $\bigl(\log(-M'')\bigr)''>0$. Writing $A=-M''>0$, this gives $A''=A\,\bigl[(\log A)''+((\log A)')^2\bigr]>0$, so $-M''$ is strictly convex, $M''$ is strictly concave and $M^{(4)}=-A''<0$.
\end{proof}

For $r\ge1/2$ each summand of \eqref{eq:H}, multiplied by $M^{1-2r}$, is log-convex separately. For $r<1/2$, which includes the Coulomb value $r=1/3$, the comparison \eqref{eq:compare} is needed.

\begin{lemma}[Quotient by a quadratic]\label{lem:quotient}
Let $M>0$ be a $C^2$ function on $[t_0,t_1]$ with $M''<0$ and $M''$ strictly concave, and let $P$ be a polynomial of degree at most two that is positive on $[t_0,t_1]$. Then $f=M/P$ cannot have critical points at both $t_0$ and $t_1$ with $f''\ge0$ at both.
\end{lemma}

\begin{proof}
Suppose it does, and let $\mu_0=f(t_0)$, $\mu_1=f(t_1)$; exchanging the roles of the endpoints if necessary, $\mu_0\le\mu_1$. At a critical point of $f$ one has $M'=fP'$ and $f''=(M''-fP'')/P$, so
\[
M''(t_0)\ge\mu_0P'',\qquad M''(t_1)\ge\mu_1P'' .
\]
Since $M''<0$ and $\mu_0>0$, the constant $P''$ is negative, and then $\mu_0\le\mu_1$ gives $M''\ge\mu_1P''$ at both endpoints. By strict concavity, $M''>\mu_1P''$ on the open interval $(t_0,t_1)$.

Let $g=M-\mu_1P$. Then $g''>0$ on $(t_0,t_1)$, so $g$ is strictly convex on $[t_0,t_1]$, and $g(t_1)=0$, $g'(t_1)=M'(t_1)-\mu_1P'(t_1)=0$. A strictly convex function lies strictly above its tangent lines away from the point of tangency, hence $g(t_0)>0$. But $g(t_0)=(\mu_0-\mu_1)P(t_0)\le0$, a contradiction.
\end{proof}

\begin{proof}[Second proof of Proposition~\ref{prop:onepeak}]
In the notation of Section~\ref{sec:chord}, $f=h/j=e^{-L}$ on $[0,1]$. By \eqref{eq:ends}, $f$ has critical points at $t=0$ and $t=1$, where $f''=-fL''$. The function $h$ is a power mean of order $r$ of the positive affine functions $\lambda_i(t)$, not all proportional, with weights $\pi_i=c_i$, so by Lemma~\ref{lem:powermean} $h''$ is negative and strictly concave. The polynomial $j$ is quadratic and positive. If $L''(0)\le0$ and $L''(1)\le0$, then $f''\ge0$ at both ends, which contradicts Lemma~\ref{lem:quotient}. This proves \eqref{eq:goal}.
\end{proof}

\section{A duality between the potential and the quotient}\label{sec:duality}

For $p\in\R^n$ different from the sources and $\lambda$ in the open simplex put
\[
D(p,\lambda)=\sum_i\lambda_iR_i(p),\qquad \Phi(p,\lambda)=\frac{G(\lambda)^{1/r}}{D(p,\lambda)},\qquad p_\lambda=\sum_i\lambda_ia_i,\qquad \Lambda_i(p)=\frac{q_iR_i(p)^{-d}}{\sum_jq_jR_j(p)^{-d}} .
\]

\begin{lemma}[Duality]\label{lem:duality}
\begin{enumerate}
\item $\Phi(p,\lambda)\le V_\alpha(p)^{1/\alpha}$, with equality if and only if $\lambda=\Lambda(p)$.
\item $\Phi(p,\lambda)\le 1/Q(\lambda)=e^{F(\lambda)}$, with equality if and only if $p=p_\lambda$.
\end{enumerate}
Consequently
\begin{equation}\label{eq:duality}
F(\Lambda(p))\ \ge\ \frac1\alpha\log V_\alpha(p),\qquad \frac1\alpha\log V_\alpha(p_\lambda)\ \ge\ F(\lambda),
\end{equation}
with equality in the first inequality exactly when $p$ is an equilibrium, and in the second exactly when $\lambda$ is a critical point of $Q$.
\end{lemma}

\begin{proof}
Since $r=\alpha/d$, each term of $G$ factors as $c_i\lambda_i^{\,r}=(q_iR_i^{-\alpha})^{1/d}(\lambda_iR_i)^{r}$. The exponents satisfy $1/d+r=1$, so H\"older's inequality gives
\[
G(\lambda)\le\Bigl(\sum_iq_iR_i^{-\alpha}\Bigr)^{1/d}\Bigl(\sum_i\lambda_iR_i\Bigr)^{r}=V_\alpha(p)^{1/d}\,D(p,\lambda)^{r},
\]
with equality if and only if $\lambda_iR_i\propto q_iR_i^{-\alpha}$, that is, $\lambda=\Lambda(p)$. Raising to the power $1/r$ and using $rd=\alpha$ gives (1). The parallel-axis identity $D(p,\lambda)=J(\lambda)+\|p-p_\lambda\|^2$ gives (2).

Taking $\lambda=\Lambda(p)$ in (1) and (2) gives the first inequality in \eqref{eq:duality}, with equality if and only if $p=p_{\Lambda(p)}$, that is, $\sum_i\Lambda_i(p)(p-a_i)=0$, which is $E(p,q)=0$. Taking $p=p_\lambda$ gives the second, with equality if and only if $\lambda=\Lambda(p_\lambda)$, which by Lemmas~\ref{lem:bary} and \ref{lem:critical} means that $\lambda$ is a critical point of $Q$.
\end{proof}

In other words $V_\alpha(p)^{1/\alpha}=\max_\lambda\Phi(p,\lambda)$ and $1/Q(\lambda)=\max_p\Phi(p,\lambda)$.

\begin{proposition}\label{prop:minmin}
Let $p\in\Pi$ be an equilibrium with barycentric coordinates $\lambda$. Then $p$ is a local minimum of $V_\alpha|_\Pi$ if and only if $\lambda$ is a local minimum of $F$, that is, a local maximum of $Q$. No nondegeneracy is assumed.
\end{proposition}

\begin{proof}
At the pair $(p,\lambda)$ both inequalities in \eqref{eq:duality} are equalities, so $F(\lambda)=\alpha^{-1}\log V_\alpha(p)$.

Suppose that $\lambda$ is a local minimum of $F$. Every $p'\in\Pi$ near $p$ is $p_{\lambda'}$ for some $\lambda'$ near $\lambda$, and the second inequality in \eqref{eq:duality} gives $\alpha^{-1}\log V_\alpha(p')\ge F(\lambda')\ge F(\lambda)=\alpha^{-1}\log V_\alpha(p)$.

Suppose that $p$ is a local minimum of $V_\alpha|_\Pi$. The map $\Lambda$ is smooth from a neighbourhood of $p$ in $\Pi$ to the simplex, and $\Lambda(p)=\lambda$. Its differential at $p$ is injective on $T\Pi$: if $D\Lambda(p)[w]=0$, then differentiating the ratios $\Lambda_i/\Lambda_k$ shows that $(p-a_i)\cdot w/R_i$ equals a constant $C$ independent of $i$; multiplying by $\lambda_iR_i$ and summing gives $0=\sum_i\lambda_i(p-a_i)\cdot w=CJ$, so $C=0$ and $w$ is orthogonal to the vectors $p-a_i$, which span $T\Pi$. By the inverse function theorem every $\lambda'$ near $\lambda$ is $\Lambda(p')$ for some $p'\in\Pi$ near $p$, and the first inequality in \eqref{eq:duality} gives $F(\lambda')\ge\alpha^{-1}\log V_\alpha(p')\ge\alpha^{-1}\log V_\alpha(p)=F(\lambda)$.
\end{proof}

\begin{proposition}\label{prop:nodegmin}
At every local minimum of $F$ on the open simplex the Hessian of $F$ is positive definite.
\end{proposition}

\begin{proof}
Let $\lambda$ be a local minimum of $F$. The Hessian of $F$ at $\lambda$ is positive semidefinite. Suppose that it is not definite, and let $\delta\ne0$, $\sum_i\delta_i=0$, be a direction with $d^2F(\lambda)[\delta,\delta]=0$. Put $\lambda(t)=\lambda+t\delta$ and, as in Section~\ref{sec:chord}, $j(t)=J(\lambda(t))$, $h(t)=G(\lambda(t))^{1/r}$ and $f=h/j=e^{F(\lambda(t))}$. Then $f$ has a local minimum at $t=0$, with $f'(0)=0$ and $f''(0)=f(0)\,d^2F(\lambda)[\delta,\delta]=0$. A function with a local minimum at a point where its first two derivatives vanish has vanishing third derivative and nonnegative fourth derivative there, so $f'''(0)=0$ and $f^{(4)}(0)\ge0$.

On the other hand $h=fj$ with $j$ a quadratic polynomial, so $h^{(4)}=f^{(4)}j+4f'''j'+6f''j''$, and at $t=0$
\[
h^{(4)}(0)=f^{(4)}(0)\,j(0)\ \ge\ 0 .
\]
But $h$ is a power mean of order $r$ of the positive affine functions $\lambda_i(t)$, which are not all proportional. By Lemma~\ref{lem:powermean}, $h^{(4)}<0$. This is a contradiction.
\end{proof}

\section{Proofs of the theorems}\label{sec:proofs}

\begin{proof}[Proof of Theorem~\ref{thm:simplex}]
For $p\in\Pi$ the field $E(p,q)$ lies in $T\Pi$, so the critical points of $V_\alpha|_\Pi$ are the equilibria of $V_\alpha$, and by Lemma~\ref{lem:bary} they lie in the open simplex. By Lemmas~\ref{lem:critical} and \ref{lem:hessian} they correspond bijectively to the critical points of $Q$, and the Hessian of $V_\alpha|_\Pi$ is positive semidefinite exactly when the Hessian of $F$ is. If $F$ had positive semidefinite Hessian at two distinct critical points $\lambda$ and $\mu$, then $d^2F(\lambda)[\delta,\delta]$ and $d^2F(\mu)[\delta,\delta]$ would both be nonnegative, against Proposition~\ref{prop:onepeak}. Finally, the Hessian at a local minimum is positive semidefinite.
\end{proof}

\begin{proof}[Proof of Theorem~\ref{thm:nondeg}]
Let $p$ be a local minimum of $V_\alpha|_\Pi$, with barycentric coordinates $\lambda$. By Proposition~\ref{prop:minmin}, $\lambda$ is a local minimum of $F$. By Proposition~\ref{prop:nodegmin} the Hessian of $F$ at $\lambda$ is positive definite, and by Lemma~\ref{lem:hessian} so is the Hessian of $V_\alpha|_\Pi$ at $p$.
\end{proof}

\begin{remark}\label{rem:threshold}
In $\Pi$, of dimension $N-1$, the Laplacian of $\|p-a\|^{-2\alpha}$ is $2\alpha(2\alpha+3-N)\|p-a\|^{-2\alpha-2}$. For $\alpha<(N-3)/2$ the Hessian of $V_\alpha|_\Pi$ has negative trace at every point, so there is no critical point with positive semidefinite Hessian. For $\alpha=(N-3)/2>0$ the restriction is harmonic: it has no local minimum, and a critical point with positive semidefinite Hessian must have vanishing Hessian; the centroid of a regular simplex with equal charges is such a point, so Theorem~\ref{thm:simplex} is not vacuous there. For $\alpha>(N-3)/2$ the same centroid is a nondegenerate minimum, since its Hessian is a scalar matrix by symmetry and has positive trace. In particular four Coulomb charges at the vertices of a tetrahedron have no local minimum in $\R^3$, as is classical, while three charges in the plane are covered for every $\alpha>0$.
\end{remark}

\begin{proof}[Proof of Theorem~\ref{thm:three}]
Assume first that the sources are noncollinear, so that $N=3$ and $\Pi$ is a plane. By Lemma~\ref{lem:bary} the equilibria of $V_\alpha$ in $\R^n$ lie in the open triangle, they are the critical points of $V_\alpha|_\Pi$, and nondegeneracy in $\R^n$ is equivalent to nondegeneracy in $\Pi$. It is therefore enough to study the critical points of the planar restriction.

\emph{Two kinds of equilibria.} Away from the sources the planar Laplacian is
\begin{equation}\label{eq:laplacian}
\Delta_{\Pi}V_\alpha=4\alpha^2\sum_iq_iR_i^{-\alpha-1}>0 .
\end{equation}
The planar Hessian at an equilibrium has positive trace, so its eigenvalues are both positive, or one positive and one zero, or one positive and one negative. In the first two cases the Hessian is positive semidefinite; in the third the equilibrium is a nondegenerate saddle. By Theorem~\ref{thm:simplex} at most one equilibrium is of the first kind. We show next that there are at most three nondegenerate saddles.

\emph{The charge map.} Let $\eta$ be the smooth map that sends a point of the open triangle to the logarithmic ratios $\bigl(\log(q_2/q_1),\log(q_3/q_1)\bigr)$ of the charge vector \eqref{eq:chargemap} for which it is an equilibrium. An equilibrium is nondegenerate exactly when $D\eta$ is invertible there. Indeed, with $q_1=1$ and $q_j=e^{\eta_j}$, the derivatives of the field with respect to the charge ratios are $\partial E/\partial\eta_j=q_jR_j^{-d}(p-a_j)=\kappa\lambda_j(p-a_j)$, $j=2,3$, which are linearly independent vectors of $T\Pi$; hence $D_\eta E$ is invertible, and differentiating $E(p,\eta(p))=0$ gives $D\eta=-(D_\eta E)^{-1}D_pE$ with $D_pE=\kappa(I-2dS)$ by Lemma~\ref{lem:bary}(3).

The map $\eta$ is proper: if $p$ tends to an interior point of the edge opposite $a_i$, then $\lambda_i\to0$ while the other coordinates and all $R_j$ have positive limits, so $q_i/\max_jq_j\to0$; if $p$ tends to the vertex $a_j$, then $R_j\le\Lambda_0^2(1-\lambda_j)^2$ with $\Lambda_0$ the longest side, so $\lambda_jR_j^{\,d}\le\Lambda_0^{2d}(1-\lambda_j)^{2d}$, while the larger of the other two charges in \eqref{eq:chargemap} is at least a positive constant times $1-\lambda_j$, and the ratio is of order $(1-\lambda_j)^{2d-1}\to0$. Hence the preimage of a compact set of charge ratios is compact, and a regular value of $\eta$ has finitely many preimages, all nondegenerate.

\emph{Index formula.} Suppose that the equilibria are finitely many. On a large circle the field $E$ points asymptotically outward and has winding number $+1$. On a small counterclockwise circle around each source the radial term dominates, again with winding number $+1$. The inner boundaries of the punctured domain are oriented clockwise, so their contributions are subtracted. Multiplying by $-1$ rotates every planar vector by $\pi$ and leaves winding numbers unchanged, so the same holds for $\nabla V_\alpha$. Index additivity on the plane with three source discs removed gives
\begin{equation}\label{eq:index}
\sum_{p}\operatorname{ind}_p\nabla V_\alpha=1-3=-2,
\end{equation}
the sum being over the equilibria. A nondegenerate minimum has index $+1$ and a nondegenerate saddle index $-1$.

\emph{Regular charge vectors.} If the charge ratio is a regular value of $\eta$, the equilibria are finitely many and nondegenerate, with $m_0\le1$ minima by Theorem~\ref{thm:simplex} and $s$ saddles. By \eqref{eq:index}, $m_0-s=-2$, so $s\le3$.

\emph{General charge vectors.} Suppose that some charge vector had $k$ distinct nondegenerate saddles. By the inverse function theorem and the continuity of the Hessian, all $k$ persist as distinct nondegenerate saddles for every charge ratio in a small neighbourhood. By Sard's theorem that neighbourhood contains a regular value of $\eta$, for which there are at most three saddles. Hence $k\le3$. Together with the first step, every charge vector has at most three nondegenerate saddles and at most one other equilibrium, so at most four equilibria; in particular the set of equilibria is finite.

\emph{The four cases.} Since the equilibria are finitely many, \eqref{eq:index} applies. If no equilibrium has positive semidefinite Hessian, all are nondegenerate saddles and \eqref{eq:index} gives two of them: case (i). If one equilibrium is a nondegenerate minimum, all the others are nondegenerate saddles and \eqref{eq:index} gives three of them: case (ii). Otherwise there is exactly one degenerate equilibrium $p$, whose Hessian has eigenvalues of signs $(+,0)$, and all the others are nondegenerate saddles. By the Morse lemma with parameters there are local coordinates $(u,v)$ centred at $p$ in which $V_\alpha|_\Pi=V_\alpha(p)+u^2+g(v)$, where $g$ is a smooth function of one variable with an isolated critical point at $0$. The index of $\nabla V_\alpha$ at $p$ is the index of $g'$ at $0$: it is $+1$, $-1$ or $0$ according as $g$ has a local minimum, a local maximum or neither. In the first case $p$ would be a degenerate local minimum of $V_\alpha|_\Pi$, which Theorem~\ref{thm:nondeg} excludes. With index $0$, \eqref{eq:index} gives two saddles: case (iii). With index $-1$ it gives one: case (iv). In particular four equilibria occur only in case (ii), and case (ii) holds exactly when there is a local minimum.

\emph{Sharpness.} Let the sources be the vertices of an equilateral triangle, with equal charges. The centroid is an equilibrium. There the operator $S$ of Lemma~\ref{lem:bary} commutes with the rotation by $2\pi/3$, so it is a scalar matrix, and $\operatorname{tr}S=1$ gives $S=\tfrac12I$. Hence $2dS-I=\alpha I$ is positive definite and the centroid is a nondegenerate minimum for every $\alpha>0$. By the previous step this configuration is in case (ii).

\emph{Collinear sources.} Finally suppose that the sources are collinear. The normal component of $E(p,q)$ with respect to their line is a positive multiple of the normal component of $p$, so every equilibrium lies on the line. On each component of the punctured line the scalar field $e(t)=\sum_iq_i(t-a_i)|t-a_i|^{-2d}$ has derivative $e'(t)=(1-2d)\sum_iq_i|t-a_i|^{-2d}<0$. It therefore has one zero in each bounded gap between consecutive sources and none on the two exterior intervals.
\end{proof}

\section{An explicit family realising the four cases}\label{sec:family}

In this section the sources are $a_1=(-1,0)$, $a_2=(1,0)$, $a_3=(0,1)$ in the plane, with charges $q_1=q_2=1$ and $q_3=q>0$. The geometry is fixed and only the charge at the apex varies. With $d=\alpha+1$ put
\[
\sigma=\sqrt{d^2+2d-1},\qquad y_*=\frac1{d+\sigma},\qquad y_h=\sigma-d,\qquad b(y)=\frac{2y\,(1-y)^{2d-1}}{(1+y^2)^{d}}\quad(0<y<1),
\]
and $q_*=b(y_*)$, $q_h=b(y_h)$.

\begin{figure}[!t]
\centering
\includegraphics[width=\textwidth]{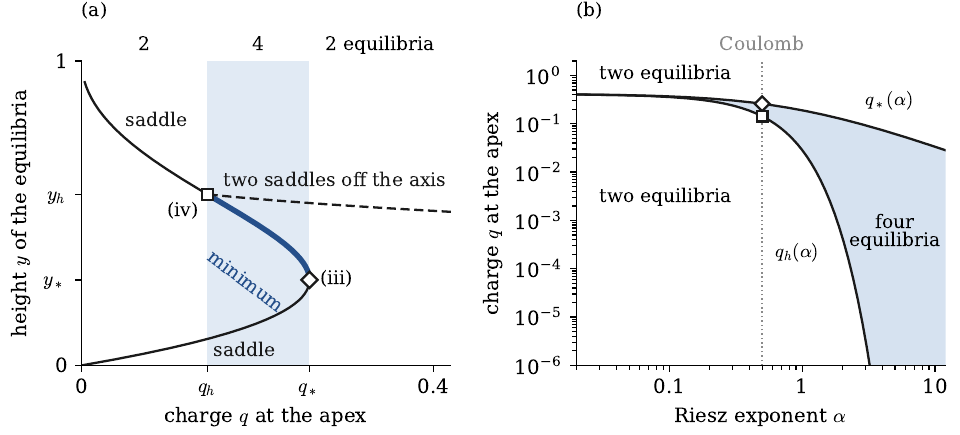}
\caption{The family of Proposition~\ref{prop:family}. (a) Coulomb exponent $\alpha=1/2$: height $y$ of the equilibria as a function of the charge $q$ at the apex. Solid curves: equilibria on the symmetry axis, given by $q=b(y)$; the heavy part is the minimum. Dashed curve: common height of the two saddles off the axis, computed numerically. The diamond is the degenerate equilibrium of case (iii), at $q_*\approx0.2592$, the square that of case (iv), at $q_h\approx0.1431$. (b) The thresholds $q_h(\alpha)$ and $q_*(\alpha)$ for all exponents, from the closed formulas: there are four equilibria exactly in the shaded band. The lower curve leaves the plotted range for $\alpha$ larger than about $3$.}
\label{fig:bifurcation}
\end{figure}

\begin{proposition}\label{prop:family}
For every $\alpha>0$ one has $0<y_*<y_h<1$ and $0<q_h<q_*$, and the equilibria of the family are as follows.
\begin{enumerate}
\item[(a)] If $q>q_*$: case (i) of Theorem~\ref{thm:three}, with no equilibrium on the symmetry axis.
\item[(b)] If $q=q_*$: case (iii), the degenerate equilibrium being $(0,y_*)$.
\item[(c)] If $q_h<q<q_*$: case (ii), the minimum being on the symmetry axis.
\item[(d)] If $q=q_h$: case (iv), the degenerate equilibrium being $(0,y_h)$; both equilibria are on the symmetry axis.
\item[(e)] If $0<q<q_h$: case (i), both equilibria being on the symmetry axis.
\end{enumerate}
In particular all four cases of Theorem~\ref{thm:three} occur for every $\alpha>0$.
\end{proposition}

\begin{proof}
The potential is even in $x$, so on the axis $x=0$ one has $\partial_xV_\alpha=0$ and $\partial_{xy}V_\alpha=0$. The points of the axis inside the triangle are $(0,y)$ with $0<y<1$, and such a point is an equilibrium if and only if $\partial_yV_\alpha(0,y)=0$. Since $V_\alpha(0,y)=2(1+y^2)^{-\alpha}+q(1-y)^{-2\alpha}$,
\begin{equation}\label{eq:axial}
\partial_yV_\alpha(0,y)=\frac{2\alpha}{(1-y)^{2d-1}}\,\bigl(q-b(y)\bigr).
\end{equation}
The equilibria on the axis are therefore the solutions of $b(y)=q$, and at such a point
\begin{equation}\label{eq:axialyy}
\partial_{yy}V_\alpha(0,y)=-\frac{2\alpha\,b'(y)}{(1-y)^{2d-1}} .
\end{equation}
A direct computation gives
\[
\frac{b'(y)}{b(y)}=\frac1y-\frac{2d-1}{1-y}-\frac{2dy}{1+y^2}=\frac{1-2dy-(2d-1)y^2}{y(1-y)(1+y^2)} .
\]
The numerator is decreasing on $(0,1)$, positive at $0$ and negative at $1$, and it vanishes exactly at $y_*$, because $(\sigma-d)(\sigma+d)=2d-1$. Hence $b$ increases on $(0,y_*)$ and decreases on $(y_*,1)$, with $b(0^+)=b(1^-)=0$: the equation $b(y)=q$ has no solution for $q>q_*$, the single solution $y_*$ for $q=q_*$, and two solutions $y_-(q)<y_*<y_+(q)$ for $0<q<q_*$.

On the axis $\partial_{xx}V_\alpha(0,y)=4\alpha(1+y^2)^{-d}\bigl[2d/(1+y^2)-1\bigr]-2\alpha q(1-y)^{-2d}$, and substituting $q=b(y)$ at an equilibrium,
\begin{equation}\label{eq:axialxx}
\partial_{xx}V_\alpha(0,y)=\frac{4\alpha}{(1+y^2)^d}\Bigl[\frac{2d}{1+y^2}-\frac1{1-y}\Bigr].
\end{equation}
The bracket is positive for $y<y_h$, zero at $y_h$ and negative for $y>y_h$, since $y_h$ is the positive root of $y^2+2dy-(2d-1)=0$. Moreover $y_h=(2d-1)y_*>y_*$ because $d>1$, and $y_h<1$ because $\sigma<d+1$. Since $b$ decreases on $(y_*,1)$, $q_h<q_*$.

By \eqref{eq:axialyy} and \eqref{eq:axialxx} an equilibrium $(0,y)$ on the axis is a nondegenerate saddle if $y<y_*$ or $y>y_h$, a nondegenerate minimum if $y_*<y<y_h$, and degenerate if $y=y_*$ or $y=y_h$. Two further remarks follow from the symmetry. First, the equilibria off the axis come in mirror pairs, so the total number of equilibria has the parity of the number of equilibria on the axis. Second, an equilibrium with positive semidefinite Hessian lies on the axis, since otherwise its mirror image would be a second one, against Theorem~\ref{thm:simplex}.

(a) There is no equilibrium on the axis, hence none with positive semidefinite Hessian: this is case (i).

(b) The only equilibrium on the axis is $(0,y_*)$, which is degenerate, so we are in case (iii) or (iv). The total number of equilibria is odd: case (iii).

(c) Here $y_*<y_+(q)<y_h$, so $(0,y_+(q))$ is a nondegenerate minimum: case (ii).

(d) Here $y_+(q)=y_h$, so $(0,y_h)$ is degenerate and we are in case (iii) or (iv). There are two equilibria on the axis, so the total number is even: case (iv), and there is no equilibrium off the axis.

(e) Here $y_-(q)<y_*$ and $y_+(q)>y_h$, so the two equilibria on the axis are nondegenerate saddles and no equilibrium has positive semidefinite Hessian: case (i), and these are the only equilibria.
\end{proof}

The counts in Proposition~\ref{prop:family} show that the two saddles off the axis exist exactly for $q>q_h$. Figure~\ref{fig:bifurcation}(a) shows the two transitions as $q$ decreases: through $q_*$, a minimum and a saddle appear together on the symmetry axis; through $q_h$, the two saddles off the axis merge with the minimum, leaving a single saddle.

As $\alpha\to0$ both thresholds tend to $\sqrt2-1$. As $\alpha\to\infty$ the ratio $q_h/q_*$ tends to zero (Figure~\ref{fig:bifurcation}(b)): on the one hand $y_*\sim1/(2d)$ gives $q_*\sim1/(e\,d)$; on the other hand $1-y_h=2/(d+1+\sigma)<1/d$, so that $q_h\le2(1-y_h)^{2d-1}<2\,d^{-(2d-1)}$.

\section{Concluding remarks}\label{sec:remarks}

The two proofs of Proposition~\ref{prop:onepeak} use the same two structural facts, that along a chord $J$ is a concave quadratic and $G^{1/r}$ a power mean of affine functions, but in different ways. The first is a computation at the two endpoints only and gives the quantitative statement \eqref{eq:sumL}, valid for any two critical points. The second uses the whole chord through the strict concavity of $h''$ and gives no quantitative bound, but isolates a property of power means, Lemma~\ref{lem:powermean}, which is also what excludes degenerate minima in Proposition~\ref{prop:nodegmin}. We do not know whether either statement implies the other, nor whether the endpoint computation alone gives Theorem~\ref{thm:nondeg}.

For large $\alpha$ the critical points of $V_\alpha$ were related in \cite{GNS} to the effective cells of the Voronoi diagram of the sources, the Morse index being the dimension of the cell, and it was conjectured there \cite[Conjecture~1.8]{GNS} that the corresponding inequalities hold for all $\alpha\ge1/2$, also for restrictions to affine subspaces. Duan has recently given counterexamples to both parts of that conjecture \cite{Duan}; in particular a restriction to a line can have two nondegenerate minima where the Voronoi count allows one. For restrictions to lines, Oliveira proved the sharp bound $2k-1$ on the number of critical points for $k$ charges and every positive exponent \cite{Oliveira}. For affinely independent sources and the restriction to their whole affine span $\Pi$, the Voronoi diagram in $\Pi$ has a single vertex, the circumcentre, and Theorem~\ref{thm:simplex} shows that in this class the bound of one critical point of index zero does hold, for every $\alpha>0$ and without genericity assumptions. It does not give the full Voronoi inequality even in this class: when the circumcentre lies outside the simplex the corresponding cell is not effective and the Voronoi count is zero.

Several questions remain open. For charges of mixed sign the equilibria need not lie in the simplex and the quotient $Q$ does not apply as it stands; for the Coulomb exponent this case is covered by \cite{Kintali,Uyar}. For more than three charges in the plane, or in general for sources that are not affinely independent, barycentric coordinates are not unique and minima of the potential no longer correspond to maxima of a function on a simplex. For $N\ge4$ charges on a simplex, Theorems~\ref{thm:simplex} and \ref{thm:nondeg} control the critical points with positive semidefinite Hessian, but we have no bound on the critical points of the other indices. For three charges, Proposition~\ref{prop:family} shows that the degenerate cases (iii) and (iv) of Theorem~\ref{thm:three} occur, but we have not described the set of all degenerate configurations for general triangles and charges.

\subsection*{Computational checks} The formulas of Sections~\ref{sec:quotient} and \ref{sec:logconvex} were compared with exact derivatives in high-precision arithmetic, the inequalities of Lemmas~\ref{lem:moment}, \ref{lem:powermean} and \ref{lem:duality} were tested on random samples and by direct minimisation, and direct searches for two minima were run on random triangles and tetrahedra over a wide range of exponents. The inequality \eqref{eq:sumL} was also tested on about seven hundred pairs of numerically computed equilibria of random three-charge configurations, none of which had more than four equilibria. The regimes of Proposition~\ref{prop:family} were confirmed by computing the equilibria directly for several exponents. No check contradicted the statements. These checks support the proofs; the scripts and logs for the second author's note are deposited with \cite{CordellaNote}.

\subsection*{Acknowledgements} The first author developed his part of this work in collaboration with OpenAI's GPT-5.6 Sol. The second author's arguments, the later extensions of the results and the computational checks were developed with the assistance of Claude (Anthropic) and ChatGPT (OpenAI). The authors take full responsibility for the statements and proofs.

\end{document}